\documentclass[a4paper, reqno]{amsart}
\usepackage{wrapfig}
\usepackage[dvips]{graphicx}
\usepackage{amsmath,amsthm,amssymb,amscd}
\usepackage{mathrsfs}
\usepackage[all]{xy}
\theoremstyle{definition}
\newtheorem{thm}{Theorem}[section]

\newtheorem{pro}[thm]{Proposition}
\newtheorem{cor}[thm]{Corollary}
\newtheorem{lem}[thm]{Lemma}

\newtheorem{rem}[thm]{Remark}

\newtheorem*{mainthm}{Theorem A}
\newtheorem*{mainthm2}{Theorem B}
\newtheorem*{mainthm3}{Theorem C}
\theoremstyle{definition}

\begin{document}
\title[Razak--Jacelon algebra and reduced free group C$^*$-algebras]
{Tensor products of the Razak--Jacelon algebra and reduced free group C$^*$-algebras}
\author{Norio Nawata}
\address{Department of Pure and Applied Mathematics, Graduate School of Information Science 
and Technology, The University of Osaka, Yamadaoka 1-5, Suita, Osaka 565-0871, Japan}
\email{nawata@ist.osaka-u.ac.jp}
\thanks{This work was supported by JSPS KAKENHI Grant Number JP26K06829.}

\begin{abstract}
Let $\mathcal{W}$ be the Razak--Jacelon algebra, that is, the unique $\mathcal{Z}$-stable simple 
separable nuclear monotracial C$^*$-algebra that is $KK$-equivalent to $\{0\}$. We show that  
$\mathcal{W}\otimes C_r^*(\mathbb{F}_{n+1})$ and 
$\mathcal{W}\otimes ((C_r^*(\mathbb{F}_n), \tau_{C_r^*(\mathbb{F}_n)})*(C([0,1]), \tau_{\mathrm{Leb}}))$ 
are isomorphic for any $n\in\mathbb{N}$, 
where $\tau_{C_r^*(\mathbb{F}_n)}$ is the unique tracial state on $C_r^*(\mathbb{F}_n)$ if $n\geq 2$ and 
the tracial state on $C_r^*(\mathbb{F}_1)=C(\mathbb{T})$ induced by the Haar measure on 
$\mathbb{T}$ if $n=1$, and $\tau_{\mathrm{Leb}}$ is the tracial state on $C([0,1])$ 
induced by the Lebesgue measure on $[0,1]$. 
Combining this result with a recent result of Shlyakhtenko, we see that
$\mathcal{W}\otimes C_r^*(\mathbb{F}_{n})$ and 
$\mathcal{W}\otimes C_r^*(\mathbb{F}_{m})$ are isomorphic for any $n, m\geq 2$. 
As a corollary, we also show that $\mathcal{O}_2\otimes C_r^*(\mathbb{F}_{n})$ and 
$\mathcal{O}_2\otimes C_r^*(\mathbb{F}_{m})$ are isomorphic for any $n, m\geq 2$. 
\end{abstract}
\maketitle
\section{Introduction}

Free groups are fundamental objects for understanding noncommutativity in the theory of
operator algebras. 
In particular, the free group factor problem, which asks whether the free group factors 
$L(\mathbb{F}_n)$ and $L(\mathbb{F}_m)$ are isomorphic for $n\neq m$, had been 
a long-standing open problem in the theory of operator algebras.
Recently, this problem was solved in a preprint by OpenAI \cite{Open}, and 
Shlyakhtenko \cite{Sh} gave another proof based on the ideas in \cite{Open}.
In particular, he showed that the C$^*$-algebra generated by
a free semicircular system $S_1, \ldots, S_n$ does not depend on
$n\in\{2, 3, \ldots, \infty\}$ up to isomorphism. 

On the other hand, at the level of reduced free group C$^*$-algebras,
Pimsner and Voiculescu \cite{PV} showed that $C_r^*(\mathbb{F}_n)$ and
$C_r^*(\mathbb{F}_m)$ are not isomorphic for $n\neq m$ by computing their
$K_1$-groups (see also \cite{Cu2} for another computation of the $K$-groups and 
\cite{GK} for a different proof).
This illustrates the importance of $K$-theory in the study of C$^*$-algebras.

$K$-theory also plays a central role in the Elliott classification program,
which aims to classify simple separable nuclear C$^*$-algebras by $K$-theoretical
invariants (see, for example, \cite{Ell, Kir, Ror, Wh, Wi} and the references therein). 
Among such C$^*$-algebras, the Cuntz algebra $\mathcal{O}_2$ \cite{Cu1} and the Razak--Jacelon
algebra $\mathcal{W}$ \cite{J, Raz} are particularly important because they are
$KK$-equivalent to $\{0\}$. 
In other words, these C$^*$-algebras have no $K$-theoretical information. 
Indeed, Kirchberg and Phillips \cite{Kir, KP, Ph} showed that if $A$ is a simple separable 
nuclear unital C$^*$-algebra, then $A\otimes \mathcal{O}_2$ is isomorphic to $\mathcal{O}_2$. 
Similarly, if $A$ is a simple separable nuclear monotracial C$^*$-algebra, then 
$A\otimes \mathcal{W}$ is isomorphic to $\mathcal{W}$ (see \cite{CE, EGLN, Na4}). 
Note that $\mathcal{O}_2$ is purely infinite, whereas $\mathcal{W}$ is monotracial and 
stably projectionless. 
In this paper, we study tensor products of these C$^*$-algebras and reduced free
group C$^*$-algebras. Our first main result is the following theorem.

\begin{mainthm}[Theorem \ref{thm:Main-1}]
For any $n\in\mathbb{N}$, we have
$$
\mathcal{W}\otimes C_r^*(\mathbb{F}_{n+1}) \cong
\mathcal{W}\otimes ((C_r^*(\mathbb{F}_n), \tau_{C_r^*(\mathbb{F}_n)})*(C([0,1]), \tau_{\mathrm{Leb}})),
$$
where $\tau_{C_r^*(\mathbb{F}_n)}$ is the unique tracial state on $C_r^*(\mathbb{F}_n)$ if $n\geq 2$ and 
the tracial state on $C_r^*(\mathbb{F}_1)=C(\mathbb{T})$ induced by the Haar measure on 
$\mathbb{T}$ if $n=1$, and $\tau_{\mathrm{Leb}}$ is the tracial state on $C([0,1])$ 
induced by the Lebesgue measure on $[0,1]$. 
\end{mainthm}

Note that the C$^*$-algebras in Theorem A are not nuclear.
Recently, the classification of non-nuclear C$^*$-algebras arising from reduced free
products has been initiated by Hirshberg and Phillips \cite{HP} and by Elliott, Li
and Niu \cite{ELN}. Our results can also be regarded as a contribution to
the classification of non-nuclear C$^*$-algebras.

Combining Theorem A with the result of Shlyakhtenko \cite{Sh}, we obtain the
following theorem.

\begin{mainthm2}[Corollary \ref{cor:main-1}]
For any $n, m\geq 2$, $\mathcal{W}\otimes C_r^*(\mathbb{F}_n)$ is isomorphic to
$\mathcal{W}\otimes C_r^*(\mathbb{F}_m)$.
\end{mainthm2}

Theorem B can be regarded as a C$^*$-analogue of the fact that
$L(\mathbb{F}_n)\bar{\otimes}\mathcal{R}\cong L(\mathbb{F}_m)\bar{\otimes}\mathcal{R}$ 
for any $n, m\geq 2$,
where $\mathcal{R}$ is the injective II$_1$ factor. This fact follows from the results of Dykema \cite{D1} 
and R\u{a}dulescu \cite{Rad} (and now also from the isomorphism of free group factors \cite{Open}). 
In fact, this analogy was our original motivation for this work.
(See also \cite{Na8, Na9} for a similar analogy between $\mathcal{W}$ and $\mathcal{R}$.)

Theorem B and the result of Kirchberg and Phillips \cite{KP}
(see also \cite{Kir, Ph}) imply the following theorem.

\begin{mainthm3}[Corollary \ref{cor:main-2}]
For any $n, m\geq 2$, $\mathcal{O}_2\otimes C_r^*(\mathbb{F}_n)$ is isomorphic to
$\mathcal{O}_2\otimes C_r^*(\mathbb{F}_m)$.
\end{mainthm3}

These results suggest that, from the viewpoint of operator algebras, it is difficult
to distinguish free groups without using $K$-theoretical (or $KK$-theoretical)
invariants. Note that the proof in \cite{GK} is based on the fundamental groups of
the unitary groups of II$_1$ factors, and hence it can be regarded as a
$K$-theoretical argument in a broad sense.

For the reader's convenience, we give a heuristic outline of the proof of Theorem A.
We regard $\mathcal{D}_n:=C_{r}^*(\mathbb{F}_{n+1})$ as a C$^*$-subalgebra of 
$\mathcal{E}_n:= (C_r^*(\mathbb{F}_n), \tau_{C_r^*(\mathbb{F}_n)})*(C([0,1]), \tau_{\mathrm{Leb}})$. 
By the approximate intertwining argument in \cite[Proposition 7.2.1]{Ror}, it suffices to show that 
there exists a sequence $\{u_k\}_{k\in\mathbb{N}}$ of unitary elements in 
$(\mathcal{W}\otimes\mathcal{E}_n)^{\sim}$ such that 
$$
(u_k)_k\in ((\mathcal{W}\otimes \mathcal{E}_n)^{\sim})^{\omega}\cap 
(\mathcal{W}\otimes\mathcal{D}_n)^{\prime}\quad \text{and} \quad
(u_k(a\otimes \vartheta )u_k^*)_k\in (\mathcal{W}\otimes\mathcal{D}_n)^{\omega}
$$
for any $a\in\mathcal{W}$. 
Here, $\lambda_{g_{n+1}}$ is the unitary element in $\mathcal{D}_n$ corresponding to one of the 
canonical free generators $g_{n+1}$ of $\mathbb{F}_{n+1}$, and 
$\vartheta$ is a generator of $C([0,1])$ such that $e^{2\pi i\vartheta}=\lambda_{g_{n+1}}$.
First, we show that there exists a sequence $\{v_k\}_{k\in\mathbb{N}}$ of unitary elements in 
$(\mathcal{W}\otimes\mathcal{E}_n)^{\sim}$ such that  
$$
[(v_k)_k]\in F(\mathcal{W}\otimes 1, \mathcal{W}\otimes\mathcal{E}_n)\cap\{\lambda_{g_{n+1}}\}^{\prime}
\quad 
\text{and} \quad (v_k(a\otimes \vartheta) v_k^*)_k\in (\mathcal{W}\otimes\mathcal{D}_n)^{\omega}
$$
for any $a\in \mathcal{W}$, 
where $F(\mathcal{W}\otimes 1, \mathcal{W}\otimes\mathcal{E}_n)$ is 
Kirchberg's relative central sequence C$^*$-algebra of 
$\mathcal{W}\otimes 1\subset \mathcal{W}\otimes\mathcal{E}_n$. 
By properties of relative central sequence C$^*$-algebras of $\mathcal{W}$ studied in 
\cite{Na4} (see also \cite{Na9}), we can find such a sequence $\{v_k\}_{k\in\mathbb{N}}$. 
An important point of the results in \cite{Na4} is that we need not assume that the ambient algebra 
is nuclear; the key assumption is strict comparison. Next, we show that 
$\{v_k\}_{k\in\mathbb{N}}$ can be replaced with $\{w_k\}_{k\in\mathbb{N}}$ such that $[(w_k)_k]$ is 
a unitary element in a certain C$^*$-subalgebra $\mathcal{I}^{\sim}$ of 
$F(\mathcal{W}\otimes 1, \mathcal{W}\otimes\mathcal{E}_n)\cap\{\lambda_{g_{n+1}}\}^{\prime}$. 
To find $\{w_k\}_{k\in\mathbb{N}}$, we also use properties of relative central sequence 
C$^*$-algebras of $\mathcal{W}$. 
Roughly speaking, $\mathcal{I}^{\sim}$ is related to the discontinuity of the logarithm on 
$\mathbb{T}$. Considering $\mathcal{I}^{\sim}$, we can reduce this problem 
(finding $\{u_k\}_{k\in\mathbb{N}}$) to analyzing a certain irreducible representation of $\mathcal{D}_n$. 
Finally, we obtain $\{u_k\}_{k\in\mathbb{N}}$ by analyzing this irreducible representation and 
using techniques of sequence algebras. 
Here, this irreducible representation is the quasi-regular representation on 
$\ell^{2}(\mathbb{F}_{n+1}/\langle g_{n+1}\rangle)$. 

\section{Preliminaries} \label{sec:preliminaries}

We say that a C$^*$-algebra $A$ is \textit{monotracial} if $A$ has a unique tracial state 
and no unbounded traces. We denote by $A^{\sim}$ the unitization algebra of $A$ (with the convention 
that $A^{\sim} =A$ if $A$ is unital). 
Let $\mathrm{GL}(A^{\sim})$ and $\mathcal{U}(A^{\sim})$ be the set of invertible elements in 
$A^{\sim}$ and the set of unitary elements in $A^{\sim}$, respectively. We also denote by 
$\mathcal{U}_0(A^{\sim})$ the connected component of the identity in $\mathcal{U}(A^{\sim})$. 
Let $A_{+}$ denote the set of positive elements in $A$. 
For a set $\Lambda$, we denote by $\{e_{\alpha,\beta}\}_{\alpha,\beta\in\Lambda}$ 
the canonical system of matrix units in $B(\ell^2(\Lambda))$, and by $\delta_\alpha$ 
the Dirac function at $\alpha\in\Lambda$.

\subsection{Reduced free product C$^*$-algebras}

We refer the reader to \cite{NS, VDN} 
for reduced free product C$^*$-algebras and free probability theory. 
We denote by $g_1, \ldots, g_{n}$ and $e$ the canonical free generators and the identity of the 
free group $\mathbb{F}_{n}$, respectively.  
Let $\lambda$ be the left regular representation of $\mathbb{F}_{n}$ on $\ell^2(\mathbb{F}_n)$. 
The reduced free group C$^*$-algebra $C_{r}^{*}(\mathbb{F}_n)$ is the C$^*$-algebra generated by 
$\lambda_{g_1}, \ldots, \lambda_{g_n}$. 
For any $n\in\mathbb{N}$, put 
$$
\mathcal{D}_n:= C_{r}^*(\mathbb{F}_{n+1}) \quad \text{and} \quad 
\mathcal{E}_n:=(C_r^{*}(\mathbb{F}_{n}), \tau_{C_{r}^*(\mathbb{F}_{n})})*
(C([0,1]), \tau_{\mathrm{Leb}}),
$$
where $\tau_{C_r^*(\mathbb{F}_n)}$ is the unique tracial state on $C_r^*(\mathbb{F}_n)$ if $n\geq 2$ and 
the tracial state $\tau_{\mathrm{Haar}}$ on $C_r^*(\mathbb{F}_1)=C(\mathbb{T})$ 
induced by the Haar measure on $\mathbb{T}$ if $n=1$, and 
$\tau_{\mathrm{Leb}}$ is the tracial state on $C([0,1])$ induced by the Lebesgue measure on $[0,1]$. 
It is well known that $\mathcal{D}_n$ and $\mathcal{E}_n$ are simple separable exact 
unital monotracial C$^*$-algebras (see \cite{A} and \cite{D2}). 
Note that $\mathcal{D}_n$ can be identified with 
$(C_r^{*}(\mathbb{F}_{n}), \tau_{C_{r}^*(\mathbb{F}_{n})})*(C(\mathbb{T}), \tau_{\mathrm{Haar}})$. 
Via the map $[0,1]\ni t \mapsto e^{2\pi i t}\in\mathbb{T}$, 
we can regard $C(\mathbb{T})$ as a C$^*$-subalgebra of $C([0,1])$, and the restriction of 
$\tau_{\mathrm{Leb}}$ to $C(\mathbb{T})$ is $\tau_{\mathrm{Haar}}$. 
Since $\tau_{C_r^*(\mathbb{F}_n)}$ and $\tau_{\mathrm{Leb}}$ are faithful, we can also regard 
$\mathcal{D}_n$ as a C$^*$-subalgebra of $\mathcal{E}_n$ by the characterization of reduced 
free product C$^*$-algebras in \cite[Section 1.5]{V1}. 
Let $\vartheta$ be the element in $C([0,1])\subset\mathcal{E}_n$ 
defined by $\vartheta(t)=t$ for any $t\in [0,1]$. 
Note that $\vartheta$ generates $C([0,1])$ as a unital C$^*$-algebra and  
$$
\lambda_{g_{n+1}}=e^{2\pi i\vartheta}
$$
under the identification above. 
 
\subsection{Kirchberg's relative central sequence C$^*$-algebras}

We refer the reader to \cite{Kir2, KR} for Kirchberg's relative central sequence 
C$^*$-algebras. Fix a free ultrafilter $\omega$ on $\mathbb{N}$. 
Let $B$ be a C$^*$-algebra, and let $A$ be a C$^*$-subalgebra of $B$. 
Put
$$
B^{\omega}:=\ell^{\infty}(\mathbb{N}, B)/\{\{ x_n\}_{n\in\mathbb{N}}\; |\; \lim_{n\to\omega}\| x_n\|=0\}.
$$
We denote by $(x_n)_n$ a representative of an element in $B^{\omega}$. 
For any tracial state $\tau$ on $B$, define a function $\tau_{\omega}$ on $B^{\omega}$ by 
$\tau_{\omega}((x_n)_n):=\lim_{n\to\omega}\tau (x_n)$ for any $(x_n)_n\in B^{\omega}$. 
Then $\tau_{\omega}$ is a well-defined tracial state on $B^{\omega}$. 
We identify $A$ and $B$ with the C$^*$-subalgebras of $B^{\omega}$ 
consisting of equivalence classes of constant sequences. Set 
$$
\mathrm{Ann}(A, B^{\omega}):=\{(x_n)_n\in B^{\omega}\cap A^{\prime}\; |\; (x_na)_n=0 \text{ for any } a\in A\}. 
$$
Then $\mathrm{Ann}(A, B^{\omega})$ is a closed ideal of $B^{\omega}\cap A^{\prime}$. 
We define the relative central sequence C$^*$-algebra $F(A, B)$ of $A\subseteq B$ by
$$
F(A, B):= (B^{\omega}\cap A^{\prime})/\mathrm{Ann}(A, B^{\omega}).
$$ 
In the case where $A=B$, we denote $F(A, A)$ by $F(A)$ and call it the central sequence C$^*$-algebra 
of $A$. 
If $\tau$ is a tracial state on $B$ such that the restriction $\tau|_{A}$ of $\tau$ to $A$ is a state,  
then $\tau_{\omega}$ induces a tracial state on $F(A, B)$ by \cite[Proposition 2.1]{Na4}. 
We denote it by the same symbol $\tau_{\omega}$ for simplicity.  
The following proposition is a slight variant of \cite[Proposition 7.2.1]{Ror}. 

\begin{pro}\label{pro:rordam-intertwining}
Let $A\subseteq B$ be a nondegenerate inclusion of separable C$^*$-algebras such that $B\subseteq 
\overline{\mathrm{GL}(B^{\sim})}$. If there exists an element $(u_n)_n$ in 
$B^{\omega}\cap A^{\prime}$ such that $[(u_n)_n]$ is a unitary element in $F(A, B)$ and 
$
(u_n^*bu_n)_n\in A^{\omega}
$ 
for any $b\in B$, then $A$ is isomorphic to $B$. 
\end{pro}
\begin{proof}
By the assumption $B\subseteq \overline{\mathrm{GL}(B^{\sim})}$, we may assume that $u_n$ is 
an invertible element in $B^{\sim}$ for any $n\in\mathbb{N}$. For any $n\in\mathbb{N}$, 
put $v_n:=u_n(u_n^*u_n)^{-1/2}$.
Since $[(u_n)_n]$ is a unitary element in $F(A, B)$, 
essentially the same argument as in the proof of \cite[Proposition 4.9]{Na2} implies that 
 $(v_n)_n$ is a unitary element in $(B^{\sim})^{\omega}\cap A^{\prime}$ such 
that $(v_na)_n=(u_na)_n$ for any $a\in A$. 
Since $A\subseteq B$ is a nondegenerate inclusion, we have $(v_n^*bv_n)_n=(u_n^*bu_n)_n$ for any 
$b\in B$. 
Therefore $v:=(v_n)_n$ is a unitary element in $(B^{\sim})^{\omega}\cap A^{\prime}$ such that 
$v^*bv\in A^{\omega}$ for any $b\in B$. 
By \cite[Proposition 7.2.1]{Ror}, we obtain the conclusion. 
\end{proof}

\subsection{Properties of $F(\mathcal{W}, \mathcal{W}\otimes \mathcal{D}_n)$ and 
$F(\mathcal{W}, \mathcal{W}\otimes\mathcal{E}_n)$}

By standard facts about tensor products of C$^*$-algebras, $\mathcal{W}\otimes \mathcal{D}_n$ 
and $\mathcal{W}\otimes \mathcal{E}_n$ are simple separable exact monotracial C$^*$-algebras. 
Since these C$^*$-algebras are 
$\mathcal{Z}$-stable, they have strict comparison by 
\cite[Corollary 4.6]{Ror2} (see also \cite[Theorem 1.2]{Rob}). 
Furthermore, \cite[Corollary 3.2]{Rob} implies that 
$\mathcal{W}\otimes \mathcal{D}_n\subset 
\overline{\mathrm{GL}((\mathcal{W}\otimes \mathcal{D}_n)^{\sim})}$
and 
$\mathcal{W}\otimes \mathcal{E}_n\subset 
\overline{\mathrm{GL}((\mathcal{W}\otimes \mathcal{E}_n)^{\sim})}$. 
Identifying $\mathcal{W}$ with the C$^*$-subalgebra $\mathcal{W}\otimes 1
\subset \mathcal{W}\otimes \mathcal{D}_n\subset \mathcal{W}\otimes \mathcal{E}_n$, we consider 
the relative central sequence C$^*$-algebras $F(\mathcal{W}, \mathcal{W}\otimes \mathcal{D}_n)$ and 
$F(\mathcal{W}, \mathcal{W}\otimes\mathcal{E}_n)$. 
Note that $F(\mathcal{W}, \mathcal{W}\otimes \mathcal{D}_n)$ can be naturally regarded as a 
C$^*$-subalgebra of $F(\mathcal{W}, \mathcal{W}\otimes\mathcal{E}_n)$. 
Let $\tau$ be the unique tracial state on $\mathcal{W}\otimes\mathcal{E}_n$.
Since $\mathcal{W}\subset \mathcal{W}\otimes \mathcal{E}_n$ is a nondegenerate inclusion, 
the restriction of $\tau$ to $\mathcal{W}$ is a state, and hence 
$\tau_{\omega}$ induces a tracial state on $F(\mathcal{W}, \mathcal{W}\otimes\mathcal{E}_n)$. 
For simplicity, we also denote by the same symbols $\tau$ and $\tau_{\omega}$ 
the unique tracial state on $\mathcal{W}\otimes \mathcal{D}_n$ 
(that is, the restriction of $\tau$ to this C$^*$-algebra) and the restriction of $\tau_{\omega}$ to 
$F(\mathcal{W}, \mathcal{W}\otimes\mathcal{D}_n)$, respectively.
By essentially the same proof as that of \cite[Theorem 3.8]{Na4}, we obtain the following theorem 
(see also \cite[Theorem 4.3]{Na9}).

\begin{thm}\label{thm:uniqueness-nawata}
Suppose that $\mathcal{B}=F(\mathcal{W}, \mathcal{W}\otimes\mathcal{D}_n)$ or 
$\mathcal{B}=F(\mathcal{W}, \mathcal{W}\otimes\mathcal{E}_n)$. Let $\Omega$ 
be a compact metrizable space, and let $\varphi$ and $\psi$ be unital homomorphisms 
from $C(\Omega)$ to $\mathcal{B}$. 
If 
$$
\tau_{\omega}(\varphi(f))=\tau_{\omega}(\psi(f))>0
$$ 
for any $f\in C(\Omega)_{+}\setminus \{0\}$, then 
$\varphi$ and $\psi$ are unitarily equivalent. 
\end{thm}

\begin{rem}
The theorem above is based on Elliott--Gong--Lin--Niu's stable uniqueness theorem 
\cite[Corollary 3.16]{EGLN} (see also \cite{DE1, DE2, EllK, G}) and techniques around property (SI) 
(see \cite{BBSTWW, KR, MS, MS3, Sa0, Sa}). 
An important point is that we need not assume that the target algebra in \cite[Theorem 3.5]{Na4} 
is nuclear; the key assumption is strict comparison. 
Note that $C_r^{*}(\mathbb{F}_n)$ itself has strict comparison for any $n\geq 2$ by \cite{AGKP} 
(see also \cite{Rob2, Rob3}). Hence we expect that this point will be useful in further studies of 
non-nuclear C$^*$-algebras. 
\end{rem}

Define a homomorphism $\iota$ from $\mathcal{E}_n$ to 
$F(\mathcal{W}, \mathcal{W}\otimes\mathcal{E}_n)$ by $\iota (x):=[(h_k\otimes x)_k]$ for any 
$x\in \mathcal{E}_n$, where $\{h_k\}_{k\in\mathbb{N}}$ is an approximate unit for $\mathcal{W}$. 
It is easy to see that $\iota$ does not depend on the choice of approximate unit and 
we have 
$\iota (\mathcal{D}_n)\subset F(\mathcal{W}, \mathcal{W}\otimes \mathcal{D}_n)$. 
Identifying $\mathcal{D}_n$ and $\mathcal{E}_n$ with $\iota(\mathcal{D}_n)$ and 
$\iota(\mathcal{E}_n)$, respectively, we regard $\mathcal{D}_n$ and $\mathcal{E}_n$ as 
C$^*$-subalgebras of $F(\mathcal{W}, \mathcal{W}\otimes\mathcal{D}_n)$ and  
$F(\mathcal{W}, \mathcal{W}\otimes\mathcal{E}_n)$, respectively. 
Note that $F(\mathcal{W}, \mathcal{W}\otimes\mathcal{D}_n)\cap \mathcal{D}_n^{\prime}$ 
and $F(\mathcal{W}, \mathcal{W}\otimes\mathcal{E}_n)\cap \mathcal{E}_n^{\prime}$ are naturally 
isomorphic to $F(\mathcal{W}\otimes\mathcal{D}_n)$ and $F(\mathcal{W}\otimes\mathcal{E}_n)$, 
respectively. 
The following lemma is a variant of \cite[Lemma 3.6]{Na2}. 

\begin{lem}\label{lem:trace-independent}
For any $[(x_k)_k]\in F(\mathcal{W}, \mathcal{W}\otimes\mathcal{E}_n)\cap \mathcal{E}_n^{\prime}$ 
and $y\in \mathcal{W}\otimes\mathcal{E}_n$, we have  
$$
\tau_{\omega}((x_ky)_k)= \tau_{\omega}([(x_k)_k])\tau (y).
$$
\end{lem}
\begin{proof}
We may assume that $[(x_k)_k]$ is a positive element. Define a function $\tau^{\prime}$ on 
$\mathcal{W}\otimes\mathcal{E}_n$ by 
$ 
\tau^{\prime}(a):= \tau_{\omega}((x_k a)_k)
$
for any $a\in  \mathcal{W}\otimes\mathcal{E}_n$. 
It can be easily checked that $\tau^{\prime}$ is a well-defined tracial positive linear functional on 
$\mathcal{W}\otimes\mathcal{E}_n$ such that 
$\| \tau^{\prime}\|=\tau_{\omega}([(x_k)_k])$. Since $\mathcal{W}\otimes\mathcal{E}_n$ is monotracial, 
we have $\tau^{\prime}=\|\tau^{\prime}\|\tau$. Consequently, we obtain the conclusion. 
\end{proof}

The following theorem is a variant of \cite[Theorem 4.4]{Na9}. 

\begin{thm}\label{thm:homotopy}
If $u$ is a unitary element 
in $F(\mathcal{W}, \mathcal{W}\otimes\mathcal{E}_n)\cap \{\lambda_{g_{n+1}}\}^{\prime}$, 
then there exists a continuous map $U$ from 
$[0,1]$ to $\mathcal{U}(F(\mathcal{W}, \mathcal{W}\otimes\mathcal{E}_n)\cap 
\{ \lambda_{g_{n+1}}\}^{\prime})$ such that $U(0)=1$ and $U(1)=u$. In particular, 
$\mathcal{U}(F(\mathcal{W}, \mathcal{W}\otimes\mathcal{E}_n)\cap \{\lambda_{g_{n+1}}\}^{\prime})$
is connected. 
\end{thm}
\begin{proof}
Since $\lambda_{g_{n+1}}$ is a Haar unitary element (with respect to $\tau_{\omega}$), 
$\tau_{\omega}(f(\lambda_{g_{n+1}}))>0$ for any $f\in C(\mathbb{T})_{+}\setminus\{0\}$. 
Note that $F(\mathcal{W})$ can be regarded as a unital C$^*$-subalgebra of 
$F(\mathcal{W}, \mathcal{W}\otimes\mathcal{E}_n)\cap \mathcal{E}_n^{\prime}$. 
Hence there exists a self-adjoint element $h$ in $F(\mathcal{W}, \mathcal{W}\otimes\mathcal{E}_n)
\cap \mathcal{E}_n^{\prime}$ such that $e^{ih}$ is a Haar unitary element 
(with respect to $\tau_{\omega}$). The rest of the proof is the same as that of 
\cite[Theorem 4.4]{Na9}, using Lemma \ref{lem:trace-independent} and Theorem 
\ref{thm:uniqueness-nawata} instead of \cite[Lemma 3.6]{Na2} and \cite[Theorem 4.3]{Na9}. 
\end{proof}

\section{Logarithm spaces}\label{sec:log}

Put 
$$
\mathrm{Log}{(\lambda_{g_{n+1}})}:= \{x\in F(\mathcal{W}, \mathcal{W}\otimes\mathcal{E}_n)\; |\; 
e^{2\pi i x}=\lambda_{g_{n+1}}, x=x^*, \mathrm{Sp}(x)\subseteq [0,1]\}
$$
and
$$
\mathcal{I}:=\{x\in F(\mathcal{W}, \mathcal{W}\otimes\mathcal{E}_n)\; |\; 
x=x\lambda_{g_{n+1}}=\lambda_{g_{n+1}}x\}.
$$
It is easy to see that $\mathcal{I}$ is a closed ideal in 
$F(\mathcal{W}, \mathcal{W}\otimes\mathcal{E}_n)\cap\{\lambda_{g_{n+1}}\}^{\prime}$. 
Note that $\vartheta\in\mathrm{Log}{(\lambda_{g_{n+1}})}$. 
In this section, we study the space $\mathrm{Log}{(\lambda_{g_{n+1}})}$. 
In particular, we show that every element in $\mathrm{Log}{(\lambda_{g_{n+1}})}$ is of the form 
$u\vartheta u^*$ for some $u$ in $\mathcal{U}_0(\mathcal{I}^{\sim})$. 

\begin{lem}\label{lem:element-log}
If $x$ is an element in $\mathrm{Log}{(\lambda_{g_{n+1}})}$, then 
$\tau_{\omega}(f(x))=\tau_{\mathrm{Leb}}(f)$ for any $f\in C([0,1])$ and $\mathrm{Sp}(x)=[0,1]$. 
\end{lem}
\begin{proof}
Since $e^{2\pi ix}$ is a Haar unitary element (with respect to $\tau_{\omega}$), this lemma is 
well-known. 
\end{proof}

\begin{pro}\label{pro:log}
We have 
$$
\mathrm{Log}{(\lambda_{g_{n+1}})}=\{u\vartheta u^*\; |\; u\in 
\mathcal{U}(F(\mathcal{W}, \mathcal{W}\otimes\mathcal{E}_n)\cap\{\lambda_{g_{n+1}}\}^{\prime})\}.
$$
In particular, $\mathrm{Log}{(\lambda_{g_{n+1}})}$ is connected. 
\end{pro}
\begin{proof}
It is obvious that $\{u\vartheta u^*\; |\; u\in 
\mathcal{U}(F(\mathcal{W}, \mathcal{W}\otimes\mathcal{E}_n)\cap\{\lambda_{g_{n+1}}\}^{\prime})\}
\subseteq \mathrm{Log}{(\lambda_{g_{n+1}})}$. 
Let $x\in \mathrm{Log}{(\lambda_{g_{n+1}})}$. 
By Lemma \ref{lem:element-log}, we have 
$\tau_{\omega}(f(x))=\tau_{\omega}(f(\vartheta))>0$ for any $f\in C([0,1])_{+}\setminus \{0\}$. 
Therefore Theorem \ref{thm:uniqueness-nawata} (or \cite[Theorem 3.8]{Na4}) implies that 
there exists a unitary element $u$ in $F(\mathcal{W}, \mathcal{W}\otimes\mathcal{E}_n)$ 
such that $x=u\vartheta u^*$. 
Since we have $u\lambda_{g_{n+1}}u^*=ue^{2\pi i\vartheta}u^*=e^{2\pi iu\vartheta u^*}
=e^{2\pi i x}=\lambda_{g_{n+1}}$, $u$ is a unitary element in 
$F(\mathcal{W}, \mathcal{W}\otimes\mathcal{E}_n)\cap\{\lambda_{g_{n+1}}\}^{\prime}$. 
This shows the reverse inclusion. 
Consequently, Theorem \ref{thm:homotopy} implies that $\mathrm{Log}{(\lambda_{g_{n+1}})}$ is connected. 
\end{proof}

The following lemma will be used in the proof of one of the main results in this paper. 

\begin{lem}\label{lem:non-empty}
The set $F(\mathcal{W}, \mathcal{W}\otimes\mathcal{D}_n)\cap\mathrm{Log}{(\lambda_{g_{n+1}})}$ 
is nonempty. 
\end{lem}
\begin{proof}
Since $F(\mathcal{W})$ can be regarded as a unital C$^*$-subalgebra of 
$F(\mathcal{W}, \mathcal{W}\otimes\mathcal{D}_n)$,
there exists a positive contraction $h$ in $F(\mathcal{W}, \mathcal{W}\otimes\mathcal{D}_n)$ 
such that $e^{2\pi i h}$ is a Haar unitary element with respect to $\tau_{\omega}$ 
(see the proof of Theorem \ref{thm:homotopy} and the first part of the proof of \cite[Theorem 4.4]{Na9} 
with a slight modification).  
Since $\lambda_{g_{n+1}}$ is also a Haar unitary element, 
Theorem \ref{thm:uniqueness-nawata} (or \cite[Theorem 3.8]{Na4}) implies that 
there exists a unitary element $u$ in $F(\mathcal{W}, \mathcal{W}\otimes\mathcal{D}_n)$ 
such that $\lambda_{g_{n+1}}=ue^{2\pi i h}u^*$. Consequently, 
$uhu^*$ is an element in 
$F(\mathcal{W}, \mathcal{W}\otimes\mathcal{D}_n)\cap\mathrm{Log}{(\lambda_{g_{n+1}})}$. 
\end{proof}

\begin{rem}
Roughly speaking, Proposition \ref{pro:log} and Lemma \ref{lem:non-empty}  
imply that there exists a sequence $\{v_k\}_{k\in\mathbb{N}}$ of 
unitary elements in $(\mathcal{W}\otimes\mathcal{E}_n)^{\sim}$ such that  
$$
[(v_k)_k]\in F(\mathcal{W}, \mathcal{W}\otimes\mathcal{E}_n)\cap\{\lambda_{g_{n+1}}\}^{\prime}
\quad 
\text{and} \quad (v_k(a\otimes \vartheta) v_k^*)_k\in (\mathcal{W}\otimes\mathcal{D}_n)^{\omega}
$$
for any $a\in \mathcal{W}$. 
\end{rem}

Using Borel functional calculus, we define 
$$
Q:= \chi_{\{1\}}(\lambda_{g_{n+1}})\in \mathcal{D}_n^{**} \quad \text{and}
\quad L:= f_0(\lambda_{g_{n+1}})\in \mathcal{D}_n^{**}, 
$$
where $\chi_{\{1\}}$ is the characteristic function of $\{1\}\subset \mathbb{T}$ and 
$f_0$ is the Borel function on $\mathbb{T}$ defined by $f_0(e^{2\pi it})=t$ for any $t\in [0,1)$.  
Since we regard $\mathcal{D}_n$ as a C$^*$-subalgebra of 
$F(\mathcal{W}, \mathcal{W}\otimes\mathcal{E}_n)$, 
we can also regard $Q$ and $L$ as elements in $F(\mathcal{W}, \mathcal{W}\otimes\mathcal{E}_n)^{**}$. 
If $x$ is an element in $\mathrm{Log}{(\lambda_{g_{n+1}})}$, then we have 
$Q=\chi_{\{0, 1\}}(x)$ in $F(\mathcal{W}, \mathcal{W}\otimes\mathcal{E}_n)^{**}$, 
where $\chi_{\{0,1\}}$ is the characteristic function of $\{0, 1\}\subset [0, 1]$. In particular, 
$Qx$ is the spectral projection of $x$ corresponding to $\{1\}$. 
For any $x\in \mathrm{Log}{(\lambda_{g_{n+1}})}$, put 
$$
P_x:= Qx\in F(\mathcal{W}, \mathcal{W}\otimes\mathcal{E}_n)^{**}. 
$$
Since $f_0(e^{2\pi i t})+\chi_{\{1\}}(e^{2\pi it})t=t$ for any $t\in [0,1]$, we have 
$$
x= L +P_x
$$
for any $x\in \mathrm{Log}{(\lambda_{g_{n+1}})}$. 
In particular, if $x$ and $y$ are elements in $\mathrm{Log}{(\lambda_{g_{n+1}})}$, then 
$$
x-y=P_x-P_y.
$$

\begin{pro}\label{pro:relation-to-I}
We have $\mathcal{I}
=\{x\in F(\mathcal{W}, \mathcal{W}\otimes\mathcal{E}_n)\; |\; x=Qx=xQ\}$. 
\end{pro}
\begin{proof}
Let $x\in \mathcal{I}$. Since $Q$ is the spectral projection of $\lambda_{g_{n+1}}$ corresponding to 
$\{1\}$ and $(1-\lambda_{g_{n+1}})x=0$, we have $Qx=x$. 
Note that $\mathcal{I}$ is a self-adjoint set because $\mathcal{I}$ is a closed ideal of 
$F(\mathcal{W}, \mathcal{W}\otimes\mathcal{E}_n)\cap\{\lambda_{g_{n+1}}\}^{\prime}$. 
Therefore we have $xQ=(Qx^*)^*=(x^*)^*=x$, and hence 
$x$ belongs to the right-hand side.  
The reverse inclusion follows from $Q=Q\lambda_{g_{n+1}}=\lambda_{g_{n+1}}Q$. 
\end{proof}

The following lemma is related to the standard fact that close projections are unitarily equivalent. 

\begin{lem}\label{lem:close-projection}
Let $x$ and $y$ be elements in $\mathrm{Log}{(\lambda_{g_{n+1}})}$. 
If $\| x-y\|<1$, then there exists an element $u$ in $\mathcal{U}_0(\mathcal{I}^{\sim})$ such that 
$y=uxu^*$.  
\end{lem}
\begin{proof}
Note that $P_x$ and $P_y$ are projections (in $F(\mathcal{W}, \mathcal{W}\otimes\mathcal{E}_n)^{**}$) 
and we have $\|P_x- P_y\|=\|x-y\|<1$. 
By the standard fact about close projections, $z:=P_yP_x+(1-P_y)(1-P_x)$ is an invertible element, 
and $u:=z|z|^{-1}$ is a unitary element (in $F(\mathcal{W}, \mathcal{W}\otimes\mathcal{E}_n)^{**}$) 
such that $uP_xu^*=P_y$ and $\|u-1\|<\sqrt{2}$. In particular, we have 
$\mathrm{Sp}(u)\neq \mathbb{T}$. Once we show that $z$ is an element in $\mathcal{I}^{\sim}$, 
we obtain the conclusion. Indeed, $u$ also belongs to $\mathcal{I}^{\sim}
\subset F(\mathcal{W}, \mathcal{W}\otimes\mathcal{E}_n)\cap\{\lambda_{g_{n+1}}\}^{\prime}$, 
and hence we have $uL=Lu$. This implies that $uxu^*=u(L+P_x)u^*=L+P_y=y$. 
Since $\mathrm{Sp}(u)\neq \mathbb{T}$, $u$ belongs to the connected component of 
the identity in $\mathcal{U}(\mathcal{I}^{\sim})$.
We now show that $z$ is an element in $\mathcal{I}^{\sim}$. 
Since $Qx=P_x=P_xQ=QP_x$ and $yQ=P_y=P_yQ=QP_y$, we have $(P_x-P_y)P_{x}=(P_x-P_y)x=(x-y)x$ and 
$P_y(P_x-P_y)=y(P_x-P_y)=y(x-y)$. 
These imply  
\begin{align*}
z-1&=P_yP_x-P_x-P_y+P_yP_x=P_y(P_x-P_y)-(P_x-P_y)P_x \\
&=y(x-y)-(x-y)x\in  F(\mathcal{W}, \mathcal{W}\otimes\mathcal{E}_n). 
\end{align*}
We also have $z-1=Q(z-1)=(z-1)Q$. 
Hence $z-1$ is an element in $\mathcal{I}$ by Proposition \ref{pro:relation-to-I}. 
Consequently, $z$ is an element in $\mathcal{I}^{\sim}$. 
\end{proof}

The following proposition is the main result of this section. 

\begin{pro}\label{pro:main-section-3}
We have
$$
\mathrm{Log}{(\lambda_{g_{n+1}})}=\{u\vartheta u^*\; |\; u\in 
\mathcal{U}_0(\mathcal{I}^{\sim})\}.
$$
\end{pro}
\begin{proof}
Put $V:=\{u\vartheta u^*\; |\; u\in \mathcal{U}_0(\mathcal{I}^{\sim})\}$. 
Note that $V$ is a nonempty subset of $\mathrm{Log}{(\lambda_{g_{n+1}})}$. 
By Lemma \ref{lem:close-projection},  $V$ is 
open. Since we have 
$$
\mathrm{Log}{(\lambda_{g_{n+1}})}\setminus V=
\bigcup_{x\in \mathrm{Log}{(\lambda_{g_{n+1}})}\setminus V}
\{u xu^*\; |\; u\in \mathcal{U}_0(\mathcal{I}^{\sim})\}, 
$$  
Lemma \ref{lem:close-projection} also implies that $\mathrm{Log}{(\lambda_{g_{n+1}})}\setminus V$ 
is open, that is, $V$ is closed. 
Therefore we obtain the conclusion by Proposition \ref{pro:log}. 
\end{proof}

\section{Construction of approximately central unitary elements}

In this section, we show that 
$$
\mathrm{Log}{(\lambda_{g_{n+1}})}=\{u\vartheta u^*\; |\; u\in 
\mathcal{U}(F(\mathcal{W}, \mathcal{W}\otimes\mathcal{E}_n)\cap\mathcal{D}_n^{\prime})\}.
$$
Note that $F(\mathcal{W}, \mathcal{W}\otimes\mathcal{E}_n)\cap\mathcal{D}_n^{\prime}$ is naturally 
isomorphic to $F(\mathcal{W}\otimes \mathcal{D}_n, \mathcal{W}\otimes \mathcal{E}_n)$. 

Let $\mathbb{E}_{n+1}$ be the unique trace preserving conditional expectation from $\mathcal{D}_n$ onto 
the C$^*$-subalgebra $C^*(\lambda_{g_{n+1}})$ generated by $\lambda_{g_{n+1}}$. 
Define a state $\rho_0$ on $C^*(\lambda_{g_{n+1}})\cong C(\mathbb{T})$ by $\rho_0(f)=f(1)$ for any 
$f\in C(\mathbb{T})$, and let $\rho:=\rho_0 \circ \mathbb{E}_{n+1}$. 
Then $\rho$ is a state on $\mathcal{D}_n$. 
The following lemma is an immediate consequence of \cite[Lemma 2.2]{AWW}. 

\begin{lem}\label{lem:pure-state}
The state $\rho$ is the unique state on $\mathcal{D}_n$ such that $\rho(\lambda_{g_{n+1}})=1$. 
In particular, $\rho$ is a pure state.
\end{lem}

We denote by the same symbol $\rho$ the unique normal extension of $\rho$ to $\mathcal{D}_n^{**}$ 
for simplicity. The following lemma is one of the key observations of this section. 

\begin{lem}\label{lem:key-state-projection}
The projection $Q$ is the support projection $s(\rho)$ of $\rho$, that is, the smallest projection 
$P$ in $\mathcal{D}_n^{**}$ such that $\rho (P)=1$. 
\end{lem}
\begin{proof}
By the definition of $\rho$, we have $\rho (Q)=1$, and hence $s(\rho)\leq Q$. 
Suppose, to the contrary, that $Q-s(\rho)$ is a non-zero projection. 
There exists a normal state $\rho^{\prime}$ on $\mathcal{D}_n^{**}$ such that 
$\rho^{\prime}(Q-s(\rho))=1$. Since $\rho^{\prime}(Q)=1$, we have $\rho^{\prime}(XQ)=\rho^{\prime}
(X)$ for any $X\in \mathcal{D}_n^{**}$. This implies that 
$\rho^{\prime}(\lambda_{g_{n+1}})=\rho^{\prime}(\lambda_{g_{n+1}}Q)=\rho^{\prime}(Q)=1$. 
Therefore Lemma \ref{lem:pure-state} implies that the restriction of $\rho^{\prime}$ to 
$\mathcal{D}_n$ is equal to $\rho$, and hence $\rho=\rho^{\prime}$ by normality. 
This is a contradiction because $\rho^{\prime}(Q-s(\rho))=\rho (Q)-\rho(s(\rho))=0$. 
\end{proof}

Let $(\pi_{\rho}, H_{\rho}, \xi_{\rho})$ be the Gelfand--Naimark--Segal (GNS) representation associated 
with $\rho$. For any projection $P$ in $\mathcal{D}_n^{**}$, we denote by $z(P)$ the central support 
projection of $P$ in $\mathcal{D}_n^{**}$. 
Since $\rho$ is a pure state, we obtain the following proposition by standard facts about the 
representation theory of C$^*$-algebras (see, for example, \cite[Proposition 3.13.6 and Section 3.8]{Ped}). 

\begin{pro}\label{pro:representation}
(1) The support projection $Q$ of $\rho$ is a minimal projection in $\mathcal{D}_n^{**}$. 
In particular, we have $QXQ=\rho (X)Q$ for any $X\in \mathcal{D}_n^{**}$.
\ \\
(2) There exists a normal isomorphism $\theta$ from $z(Q)\mathcal{D}_n^{**}$ onto $B(H_{\rho})$ 
such that $\theta (z(Q)x)=\pi_{\rho}(x)$ for any $x\in \mathcal{D}_n$. 
\end{pro}

Let $\Gamma_{n+1}:=\mathbb{F}_{n+1}/\langle g_{n+1}\rangle$ be the set of 
left cosets of $\langle g_{n+1}\rangle$ in $\mathbb{F}_{n+1}$.  
Note that $(\pi_{\rho}, H_{\rho}, \xi_{\rho})$ can be identified with the quasi-regular 
representation on $\ell^2(\Gamma_{n+1})$. 
Indeed, since we have $\rho (\lambda_t)=1$ if $t\in \langle g_{n+1}\rangle$ and 
$\rho (\lambda_t)=0$ if $t\notin \langle g_{n+1}\rangle$, 
it can be easily checked that the map from $H_{\rho}$ to 
$\ell^2(\Gamma_{n+1})$ defined by 
$\pi_{\rho}(\lambda_{s})\xi_{\rho} \mapsto \delta_{[s]}$ 
for any $s\in\mathbb{F}_{n+1}$ is a well-defined unitary operator from $H_{\rho}$ onto 
$\ell^2(\Gamma_{n+1})$. 
For any $[s], [t]\in \Gamma_{n+1}$, put
$$
E_{[s], [t]}:=\lambda_{s}Q\lambda_{t}^*\in z(Q)\mathcal{D}_n^{**}.
$$
Since $Q=Q\lambda_{g_{n+1}}=\lambda_{g_{n+1}}Q$, $E_{[s], [t]}$ does not depend on the choice of 
representatives $s$ and $t$.  
Under the identification above, Proposition \ref{pro:representation} (1) implies that 
$$
\theta(E_{[s], [t]})=e_{[s], [t]}
$$ 
for any $[s], [t]\in\Gamma_{n+1}$. 
As in Section \ref{sec:log}, since we regard $\mathcal{D}_n$ as a C$^*$-subalgebra of 
$F(\mathcal{W}, \mathcal{W}\otimes\mathcal{E}_n)$, we can also regard $z(Q)$ and 
$E_{[s], [t]}$ as elements 
in $F(\mathcal{W}, \mathcal{W}\otimes\mathcal{E}_n)^{**}$, in the same way as $Q$ and $L$.
Define a map $\Theta$ from 
$z(Q)F(\mathcal{W}, \mathcal{W}\otimes\mathcal{E}_n)^{**}z(Q)$ to 
$B(\ell^2(\Gamma_{n+1}))\bar{\otimes} 
QF(\mathcal{W}, \mathcal{W}\otimes\mathcal{E}_n)^{**}Q$ 
by 
$$
\Theta (X):= \sum_{[s], [t]\in \Gamma_{n+1}}e_{[s], [t]}\otimes 
E_{[e], [s]}XE_{[t], [e]}
$$
for any $X\in z(Q)F(\mathcal{W}, \mathcal{W}\otimes\mathcal{E}_n)^{**}z(Q)$, where the sum 
converges in the $\sigma$-strong topology. 

\begin{pro}\label{pro:isom-theta}
(1) The map $\Theta$ is a normal isomorphism from 
$z(Q)F(\mathcal{W}, \mathcal{W}\otimes\mathcal{E}_n)^{**}z(Q)$ onto $B(\ell^2(\Gamma_{n+1}))
\bar{\otimes} QF(\mathcal{W}, \mathcal{W}\otimes\mathcal{E}_n)^{**}Q$. \ \\
(2) If $X$ is an element in $z(Q)\mathcal{D}_{n}^{**}$, then 
$$
\Theta (X)=\theta (X)\otimes Q.
$$ 
(3) If $x$ is an element in $\mathcal{I}$, then 
$$
x(1-z(Q))=(1-z(Q))x=0 \quad \text{and} \quad  
\Theta (x)=e_{[e], [e]}\otimes x.
$$ 
(4) If $x$ is an element in $\mathrm{Log}(\lambda_{g_{n+1}})$, then 
$$
xz(Q)=z(Q)x, \quad x(1-z(Q))=L(1-z(Q))
$$  
and 
$$
\Theta(xz(Q))
=\theta (Lz(Q))\otimes Q+e_{[e],[e]}\otimes P_x.
$$
\end{pro}
\begin{proof}
(1) Since we have $E_{[e], [e]}=Q$ and 
$\left\{E_{[s], [t]}\right\}_{[s], [t]\in\Gamma_{n+1}}$ is a system of matrix units with 
$\sum_{[s]\in \Gamma_{n+1}}E_{[s], [s]}=z(Q)$ by Proposition \ref{pro:representation} (2) and 
$\sum_{[s]\in\Gamma_{n+1}}e_{[s],[s]}=1$ in $B(H_{\rho})$, we obtain (1). 
\ \\
(2) By the definition of $\Theta$, we have $\Theta(E_{[s], [t]})=e_{[s], [t]}\otimes Q$. 
Since $\lambda_{r}z(Q)=\sum_{[s]\in \Gamma_{n+1}}E_{[rs], [s]}$ for any $r\in\mathbb{F}_{n+1}$, 
we have $\Theta(\lambda_{r}z(Q))=\sum_{[s]\in\Gamma_{n+1}}e_{[rs], [s]}\otimes Q
=\theta(\lambda_{r}z(Q))\otimes Q$. By normality and linearity of $\Theta$, 
we obtain (2). 
\ \\
(3) Since $x=QxQ=E_{[e], [e]}xE_{[e], [e]}$ by Proposition \ref{pro:relation-to-I}, we obtain (3). 
\ \\
(4) Note that $x=L+P_{x}$. We have $z(Q)L=Lz(Q)$ because 
$L$ is a Borel function of $\lambda_{g_{n+1}}$ and $z(Q)\lambda_{g_{n+1}}=\lambda_{g_{n+1}}z(Q)$.   
Since $P_x\leq Q\leq z(Q)$, we have $xz(Q)=z(Q)x$ and $x(1-z(Q))=L(1-z(Q))$. 
By (2), we have $\Theta (Lz(Q))=\theta(Lz(Q))\otimes Q$. 
Since $P_x=QP_xQ$, we have $\Theta(P_x)=e_{[e], [e]}\otimes P_x$ by the same argument as in (3). 
Consequently, we obtain (4). 
\end{proof}

We now consider some properties of the quasi-regular representation on $\ell^2(\Gamma_{n+1})$. 
Put 
$$
\tilde{L}:=\theta(Lz(Q))\in B(\ell^2(\Gamma_{n+1})).
$$
By Proposition \ref{pro:isom-theta} (4), we have $\Theta(xz(Q))=\tilde{L}\otimes Q+e_{[e],[e]}\otimes P_x$ 
for any $x\in\mathrm{Log}(\lambda_{g_{n+1}})$. 
Furthermore, since $\theta$ is a normal isomorphism, 
Proposition \ref{pro:representation} (2) implies that $\tilde{L}=f_0(\pi_{\rho}(\lambda_{g_{n+1}}))$, 
where $f_0$ is the Borel function defined in Section \ref{sec:log}. 
Define a function $d$ on $\Gamma_{n+1}$ by 
$$
d([s]):=\min\{|t|\; |\; t\in [s]\}
$$ 
for any $[s]\in\Gamma_{n+1}$, where $|t|$ is the word length of $t$ with respect to the canonical free 
generators $g_1, \ldots, g_{n+1}$. 
Let $S_0$ be the set of nonempty reduced words that neither begin nor end with $g_{n+1}^{\pm 1}$.

\begin{lem}\label{lem:length-function}
(1) For any $s\in \mathbb{F}_{n+1}$ and $1\leq j \leq n+1$, we have 
$$
|d([g_{j}^{\pm 1}s])-d([s])|\leq 1. 
$$
(2) If $s$ is an element in $S_0$, then $d([g_{n+1}^ms])=|m|+|s|$ for any $m\in\mathbb{Z}$. 
\end{lem}
\begin{proof}
(1) Let $t$ be an element in $[s]$ such that $|t|=d([s])$. 
Since $|g_j^{\pm 1}t|\leq |t|+1$, we have $d([g_{j}^{\pm 1}s])\leq d([s])+1$. 
Applying this inequality to $g_{j}^{\pm 1}s$ and $g_{j}^{\mp 1}$ in place of 
$s$ and $g_j^{\pm 1}$, respectively, we obtain $d([s])\leq d([g_{j}^{\pm 1}s])+1$. 
Therefore we obtain the conclusion. \ \\
(2) If $t$ is an element in $[g_{n+1}^{m}s]$, then there exists an integer $m^{\prime}$ such that 
$t=g_{n+1}^{m}sg_{n+1}^{m^{\prime}}$. Since $s\in S_0$, $g_{n+1}^{m}sg_{n+1}^{m^{\prime}}$ is a 
reduced word. Hence $|t|=|m|+|s|+|m^{\prime}|$. Consequently, we have $d([g_{n+1}^ms])=|m|+|s|$. 
\end{proof}

For any $s\in S_0$, put
$$
O_s:=\{[g^m_{n+1}s]\; |\; m\in\mathbb{Z}\}. 
$$
Note that if $s$ is an element in $S_0$, then $g_{n+1}^{m}sg_{n+1}^{m^{\prime}}$ is
a reduced word for any $m, m^{\prime}\in\mathbb{Z}$.
Hence if $[g_{n+1}^{m}s]= [g_{n+1}^{m^{\prime}}s^{\prime}]$ for some $s, s^{\prime}\in S_0$
and $m, m^{\prime}\in\mathbb{Z}$, then $s=s^{\prime}$ and $m=m^{\prime}$. 
Furthermore, it is easy to see that every $\langle g_{n+1}\rangle$-orbit in $\Gamma_{n+1}$ is 
either $\{[e]\}$ or $O_s$ for some $s\in S_0$. Therefore we have 
$$
\Gamma_{n+1}=\{[e]\}\sqcup \bigsqcup_{s\in S_0} O_s, 
$$ 
and hence 
$$
\ell^2(\Gamma_{n+1})=\mathbb{C}\delta_{[e]}\oplus
\bigoplus_{s\in S_0}\ell^{2}(O_s). 
$$
Note that each summand is invariant under $\pi_{\rho}(\lambda_{g_{n+1}})$ and 
$\pi_{\rho}(\lambda_{g_{n+1}})^*$. 
Since $\tilde{L}=f_0(\pi_{\rho}(\lambda_{g_{n+1}}))$, each summand is also invariant under $\tilde{L}$.
Put 
$$
\tilde{L}^{(s)}:= \tilde{L}|_{\ell^2(O_s)}\in B(\ell^2(O_s))
$$ 
for any $s\in S_0$ and 
$$
\tilde{L}^{(0)}:=\tilde{L}|_{\mathbb{C}\delta_{[e]}}\in B(\mathbb{C}\delta_{[e]}). 
$$
Note that we have $\tilde{L}^{(0)}=0$. 
Since $m\mapsto [g_{n+1}^{m}s]$ is a bijection from $\mathbb{Z}$ onto $O_{s}$ as above, 
$\ell^{2}(O_s)$ can be identified with $\ell^2(\mathbb{Z})$. 
Motivated by this identification, for any $T\in B(\ell^2(O_s))$ and $m,m^{\prime}\in\mathbb{Z}$, 
put 
$$
T_{m, m^{\prime}}:= \langle T\delta_{[g_{n+1}^{m^{\prime}}s]}, 
\delta_{[g_{n+1}^{m}s]}\rangle\in\mathbb{C}. 
$$ 

\begin{lem}\label{lem:matrix-coefficients-log}
With notation as above, we have 
$$
\tilde{L}^{(s)}_{m, m^{\prime}}=\left\{\begin{array}{cl}
\frac{i}{2\pi(m-m^{\prime})} & \text{if } m\neq m^{\prime}   \\
\frac{1}{2} & \text{if } m=m^{\prime}
\end{array}
\right.
$$
for any $s\in S_0$ and $m, m^{\prime}\in\mathbb{Z}$. 
\end{lem}
\begin{proof}
Identify $\ell^2(O_s)$ with $\ell^2(\mathbb{Z})$ via 
$\delta_{[g_{n+1}^ms]}\mapsto\delta_m$, and 
$\ell^2(\mathbb{Z})$ with $L^2(\mathbb{T}, \mu)$ via the Fourier transform 
$\delta_m \mapsto z^m$, where $\mu$ is the Haar measure on $\mathbb{T}$. 
Since $\pi_{\rho}(\lambda_{g_{n+1}})|_{\ell^2(O_s)}$ corresponds to the bilateral shift operator on 
$\ell^2(\mathbb{Z})$, this corresponds to the multiplication operator by $z$ on $L^2(\mathbb{T})$. 
Therefore we have 
$$
\tilde{L}^{(s)}_{m ,m^{\prime}}=\int_{\mathbb{T}} f_0(z)z^{m^{\prime}-m}d\mu (z)
=\int_{0}^{1} te^{2\pi it(m^{\prime}-m)}\; dt. 
$$
By elementary computations, we obtain the conclusion. 
\end{proof}

For any real numbers $a, b>0$, put
$$
k(a, b):=\left\{\begin{array}{cl}
\frac{\log{a}-\log{b}}{a-b} & \text{if } a\neq b   \\
\frac{1}{a} & \text{if } a=b
\end{array}
\right..
$$
The proof of the following lemma is based on the Schur test (see, for example, \cite[Theorem 5.2]{HS}). 

\begin{lem}\label{lem:estimate}
Let $N$ be a natural number, and let $a_{m}:= N+ |m|$ for any $m\in\mathbb{Z}$. Then we have 
$$
\sum_{m, m^{\prime}\in\mathbb{Z}}k(a_{m}, a_{m^{\prime}})|f(m^{\prime})||g(m)|\leq 2\pi^2\| f\|_2 \|g\|_2
$$
for any $f, g\in \ell^2(\mathbb{Z})$. 
\end{lem}
\begin{proof}
Fix a real number $a>0$, and define a function $h$ on $(0, \infty)$ by 
$h(y):=k(a, y)$ for any $y\in (0,\infty)$. 
Since we have $h(y)=\int_{0}^{1}\frac{1}{ta+(1-t)y}\; dt$, $h$ is a continuous positive 
decreasing function on $(0,\infty)$, and hence $y\mapsto h(y)y^{-1/2}$ is also 
a continuous positive decreasing function on $(0,\infty)$. 
Therefore, using Tonelli's theorem and the change of variables $y=\frac{ta}{1-t}x$, we have 
\begin{align*}
\sum_{b=1}^{\infty}k(a, b)b^{-1/2}
&\leq \int_{0}^{\infty} h(y)y^{-1/2}\; dy
=\int_{0}^{\infty}\int_{0}^{1} \frac{y^{-1/2}}{ta+(1-t)y}\; dt\; dy \\
&=\int_{0}^{1}\int_{0}^{\infty}\frac{y^{-1/2}}{ta+(1-t)y}\; dy\; dt \\ 
&= a^{-1/2} \int_{0}^{1}  t^{-1/2}(1-t)^{-1/2}\int_{0}^{\infty}\frac{x^{-1/2}}{1+x}\; dx\; dt \\
&= a^{-1/2} \int_{0}^{\infty}\frac{x^{1/2-1}}{(1+x)^{1/2+1/2}}\; dx\int_{0}^{1}  t^{1/2-1}(1-t)^{1/2-1}\; dt \\ 
&= a^{-1/2}B(1/2, 1/2)^2=\pi^2a^{-1/2},
\end{align*}
where $B$ is the beta function. 
Note that for any $b>0$, the cardinality of $\{m^{\prime}\in\mathbb{Z}\; | \; b=a_{m^{\prime}}\}$ 
is less than or equal to $2$. Hence we have 
$$
\sum_{m^{\prime}\in\mathbb{Z}}k(a_m, a_{m^{\prime}})a_{m^{\prime}}^{-1/2}
\leq 2 \sum_{b=1}^{\infty} k(a_m, b)b^{-1/2}\leq 2\pi^2 a_{m}^{-1/2}
$$
by the estimate above. Similarly, we have 
$$
\sum_{m\in\mathbb{Z}}k(a_m, a_{m^{\prime}})a_{m}^{-1/2}\leq  2\pi^2 a_{m^{\prime}}^{-1/2}.
$$
Therefore we obtain the conclusion by the Schur test. Indeed, since we have 
\begin{align*}
&k(a_{m}, a_{m^{\prime}})|f(m^{\prime})||g(m)| \\
&=\left(k(a_{m}, a_{m^{\prime}})\frac{a_{m^{\prime}}^{-1/2}}{a_m^{-1/2}}\right)^{1/2}
|g(m)|\left(k(a_{m}, a_{m^{\prime}})\frac{a_{m}^{-1/2}}{a_{m^{\prime}}^{-1/2}}\right)^{1/2}
|f(m^{\prime})|,
\end{align*}
the Cauchy--Schwarz inequality implies that 
\begin{align*}
&\sum_{m, m^{\prime}\in\mathbb{Z}}k(a_{m}, a_{m^{\prime}})|f(m^{\prime})||g(m)| \\
&\leq \left(\sum_{m, m^{\prime}\in\mathbb{Z}}\frac{|g(m)|^2}{a_m^{-1/2}}
k(a_{m}, a_{m^{\prime}})a_{m^{\prime}}^{-1/2}\right)^{1/2}
\left(\sum_{m, m^{\prime}\in\mathbb{Z}}\frac{|f(m^{\prime})|^2}{a_{m^{\prime}}^{-1/2}}
k(a_{m}, a_{m^{\prime}})a_{m}^{-1/2}\right)^{1/2} \\
&\leq 2\pi^2 \|f\|_2\|g\|_2.
\end{align*}
\end{proof}

\begin{cor}\label{cor:operator-valued-estimate}
Let $N$ be a natural number, $C>0$, and $M$ a von Neumann algebra.
Put $a_{m}:= N+ |m|$ for any $m\in\mathbb{Z}$.
If $\{X_{m, m^{\prime}}\}_{m, m^{\prime}\in \mathbb{Z}}$ is a family of elements in $M$ such that
$$
\| X_{m, m^{\prime}}\| \leq  Ck(a_m, a_{m^{\prime}})
$$
for any $m, m^{\prime}\in \mathbb{Z}$, then
$$
\left\|\sum_{m,m^{\prime}\in F}e_{m, m^{\prime}} \otimes X_{m, m^{\prime}}\right\|\leq 2\pi^2 C
$$
for any finite subset $F$ of $\mathbb{Z}$. In particular, the sum
$\sum_{m,m^{\prime}\in\mathbb{Z}}e_{m, m^{\prime}} \otimes X_{m, m^{\prime}}$ converges
in the $\sigma$-strong topology to an element $X$ in $B(\ell^2(\mathbb{Z}))\bar{\otimes} M$
such that $\| X\|\leq 2\pi^2 C$.
\end{cor}
\begin{proof}
Assume that $M\subseteq B(H)$. For any $f, g\in \ell^2(\mathbb{Z}, H)$ with finite support, 
the assumption and Lemma \ref{lem:estimate} imply that 
\begin{align*}
\left|\left\langle \left(\sum_{m,m^{\prime}\in F}e_{m, m^{\prime}} \otimes X_{m, m^{\prime}}\right)f, g
\right\rangle\right|
&\leq C\sum_{m, m^{\prime}\in F}k(a_m, a_{m^{\prime}})\|f(m^{\prime})\|\|g(m)\| \\
&\leq 2\pi^2 C\| f\|_2 \| g\|_2. 
\end{align*}
Hence we obtain
$$
\left\|\sum_{m,m^{\prime}\in F}e_{m, m^{\prime}} \otimes X_{m, m^{\prime}}\right\|\leq 2\pi^2 C. 
$$
Since $F$ is arbitrary, the conclusion follows from this estimate and a standard argument on matrix units.
\end{proof}

The following lemma is the key step in the proof of Corollary \ref{cor:central-unitary}, 
which is the main result of this section.

\begin{lem}\label{lem:key-central-unitary}
If $x$ is a self-adjoint element in $\mathcal{I}$, then there exists a unitary element $u$ in 
$F(\mathcal{W}, \mathcal{W}\otimes\mathcal{E}_n)\cap\mathcal{D}_n^{\prime}$ such that 
$e^{ix}\vartheta e^{-ix}=u\vartheta u^*$. 
\end{lem}
\begin{proof}
By a diagonal argument, it is enough to show that for any $\varepsilon>0$, 
there exists a unitary element $u_{\varepsilon}$ in 
$F(\mathcal{W}, \mathcal{W}\otimes \mathcal{E}_n)$ such that 
$\| [u_{\varepsilon}, \lambda_{g_{j}}]\|<\varepsilon$ for any $1\leq j\leq n+1$ and 
$\| e^{ix}\vartheta e^{-ix}- u_{\varepsilon}\vartheta u_{\varepsilon}^*\|<\varepsilon$. 

Let $\varepsilon>0$. For simplicity, put 
$$
M:= QF(\mathcal{W}, \mathcal{W}\otimes\mathcal{E}_n)^{**}Q. 
$$
Fix a natural number $K$ such that $1/K\leq \varepsilon/(\pi\| x\|+1)$. 
Define a function $\phi$ on $\Gamma_{n+1}$ by 
$$
\phi ([s]):= \max\left\{0, 1- \frac{\log{(1+d([s]))}}{K}\right\}
$$
for any $[s]\in \Gamma_{n+1}$. 
For any $[s]\in\Gamma_{n+1}$, put
$$
v([s]):=e^{i\phi ([s])x}\in \mathcal{I}^{\sim}\subset F(\mathcal{W}, \mathcal{W}\otimes\mathcal{E}_n).
$$
Note that $v([e])=e^{ix}$ and we have 
$$
\| v([s])- v([t])\| \leq |\phi ([s])-\phi ([t])| \| x\|\leq  \frac{\| x\|}{K} 
|\log{(1+d([s]))}-\log{(1+d([t]))}| \eqno{(4.9.1)} 
$$
for any $[s], [t]\in \Gamma_{n+1}$. Furthermore, we have 
$$
\| v([s])- v([t])\|\leq \frac{ \| x\|}{K}|d([s])-d([t])| \eqno{(4.9.2)}
$$
for any $[s], [t]\in \Gamma_{n+1}$. Since $\phi ([s])=0$ for sufficiently large $d([s])$, 
we have $v([s])=1$ for all but finitely many $[s]\in \Gamma_{n+1}$. 
Since $v([s])-1\in \mathcal{I}$, we have 
$\lambda_{t}(v([s])-1)\lambda_{t}^*=\lambda_{t^{\prime}}(v([s])-1)\lambda_{t^{\prime}}^*$ 
for any $[s]\in \Gamma_{n+1}$ and $t, t^{\prime}\in\mathbb{F}_{n+1}$ with $[t]=[t^{\prime}]$. 
Therefore we can define 
$$
u_{\varepsilon}:= 1+ \sum_{[s]\in \Gamma_{n+1}}\lambda_s(v([s])-1)\lambda_s^*\in 
F(\mathcal{W}, \mathcal{W}\otimes\mathcal{E}_n). 
$$
Since $z(Q)$ belongs to the center of $\mathcal{D}_n^{**}$, 
Proposition \ref{pro:isom-theta} (3) implies that 
$$
(1-z(Q))u_{\varepsilon}=1-z(Q)=u_{\varepsilon}(1-z(Q)). \eqno{(4.9.3)}
$$
Note that we have $\lambda_{s}(v([s])-1)\lambda_{s}^*=\lambda_{s}Q(v([s])-1)Q\lambda_s^{*}=
E_{[s], [e]}(v([s])-1)E_{[e], [s]}$ for any $[s]\in\Gamma_{n+1}$. 
Hence we have 
$$
\Theta (z(Q)u_{\varepsilon})= \sum_{[s]\in\Gamma_{n+1}} e_{[s],[s]}\otimes v([s])Q. \eqno{(4.9.4)}
$$
Since $\Theta (z(Q)u_{\varepsilon})$ is a unitary element in $B(\ell^2(\Gamma_{n+1}))
\bar{\otimes} M$ and (4.9.3) holds, 
$u_{\varepsilon}$ is a unitary element in $F(\mathcal{W}, \mathcal{W}\otimes \mathcal{E}_n)$. 

Fix $1\leq j\leq n+1$. Changing variables $[t]=[g_{j}s]$, we have 
$$
\lambda_{g_{j}}u_{\varepsilon}\lambda_{g_{j}}^*=1+\sum_{[t]\in \Gamma_{n+1}}
\lambda_t(v([g_{j}^{-1}t])-1)\lambda_t^*.
$$
Hence $u_{\varepsilon}-\lambda_{g_{j}}u_{\varepsilon}\lambda_{g_{j}}^*$ is an element in 
$z(Q)F(\mathcal{W}, \mathcal{W}\otimes\mathcal{E}_n)^{**}z(Q)$ and we have 
$$
\Theta (u_{\varepsilon}-\lambda_{g_{j}}u_{\varepsilon}\lambda_{g_{j}}^*)= 
\sum_{[s]\in\Gamma_{n+1}} e_{[s],[s]}\otimes (v([s])-v([g_{j}^{-1}s]))Q.
$$
Therefore we have 
\begin{align*}
\| [u_{\varepsilon}, \lambda_{g_{j}}]\| &=\| u_{\varepsilon}-\lambda_{g_{j}}u_{\varepsilon}\lambda_{g_{j}}^*\|
=\sup_{[s]\in\Gamma_{n+1}}\| v([s])-v([g_{j}^{-1}s])\| \\
(4.9.2) \quad & \leq \frac{\| x\|}{K}\sup_{[s]\in\Gamma_{n+1}}|d([s])-d([g_{j}^{-1}s])| \\
\text{Lemma } \ref{lem:length-function} (1)\quad & \leq \frac{\| x\|}{K}<\varepsilon. 
\end{align*}

Since we have $(1-z(Q))e^{ix}=1-z(Q)=e^{ix}(1-z(Q))$ by Proposition \ref{pro:isom-theta} (3) 
and (4.9.3) holds, $e^{ix}\vartheta e^{-ix}- u_{\varepsilon}\vartheta u_{\varepsilon}^*$ 
is an element in $z(Q)F(\mathcal{W}, \mathcal{W}\otimes\mathcal{E}_n)^{**}z(Q)$. 
Note that $\vartheta$ and $e^{ix}\vartheta e^{-ix}$ are elements in 
$\mathrm{Log}{(\lambda_{g_{n+1}})}$. Hence 
Proposition \ref{pro:isom-theta} (4) and (4.9.4) imply 
$$
\Theta(e^{ix}\vartheta e^{-ix}z(Q))=\tilde{L}\otimes Q+e_{[e],[e]}\otimes P_{e^{ix}\vartheta e^{-ix}}
=\tilde{L}\otimes Q+e_{[e],[e]}\otimes v([e])P_{\vartheta}v([e])^*
$$
and 
$$
\Theta(u_{\varepsilon}\vartheta u^*_{\varepsilon}z(Q))=
V(\tilde{L}\otimes Q)V^*
+e_{[e],[e]}\otimes v([e])P_{\vartheta}v([e])^*, 
$$
where $V:=\Theta (z(Q)u_{\varepsilon})$. 
Therefore we have 
$$
\Theta (e^{ix}\vartheta e^{-ix}- u_{\varepsilon}\vartheta u_{\varepsilon}^*)=
\tilde{L}\otimes Q- V(\tilde{L}\otimes Q)V^*.
$$
Note that we have 
$$
\| e^{ix}\vartheta e^{-ix}- u_{\varepsilon}\vartheta u_{\varepsilon}^*\|
=\|\tilde{L}\otimes Q- V(\tilde{L}\otimes Q)V^*\|=\| [\tilde{L}\otimes Q, V]\|. \eqno{(4.9.5)}
$$
By (4.9.4), we see that $[\tilde{L}\otimes Q, V]$ is of the form 
$$
[\tilde{L}^{(0)}\otimes Q, V^{(0)}] \oplus \bigoplus_{s\in S_0}
[\tilde{L}^{(s)}\otimes Q, V^{(s)}], \eqno{(4.9.6)}
$$
where  $V^{(0)}\in B(\mathbb{C}\delta_{[e]})\bar{\otimes} M$ and 
$V^{(s)}\in B(\ell^2(O_s))\bar{\otimes} M$ are the restrictions of $V$. 
Since $\tilde{L}^{(0)}=0$, we have  $[\tilde{L}^{(0)}\otimes Q, V^{(0)}]=0$.
Fix $s\in S_0$, and identify $\ell^{2}(O_s)$ with $\ell^2(\mathbb{Z})$ via the bijection 
$[g_{n+1}^{m}s]\mapsto m$. 
By elementary computations, we see that 
$$
[\tilde{L}^{(s)}\otimes Q, V^{(s)}]
=\sum_{m,m^{\prime}\in\mathbb{Z}}e_{m, m^{\prime}}\otimes \tilde{L}^{(s)}_{m, m^{\prime}}
(v([g_{n+1}^{m^{\prime}}s])-v([g_{n+1}^{m}s])). 
$$
Put $X_{m, m^{\prime}}:= \tilde{L}^{(s)}_{m, m^{\prime}}(v([g_{n+1}^{m^{\prime}}s])-v([g_{n+1}^{m}s]))
\in \mathcal{I}\subset M$ and $a_{m}:=1+|s|+|m|$ for any $m, m^{\prime}\in \mathbb{Z}$. 
Note that we have $a_{m}=1+d([g_{n+1}^{m}s])$ by Lemma \ref{lem:length-function} (2). 
Hence if $a_{m}=a_{m^{\prime}}$, then $d([g_{n+1}^{m}s])=d([g_{n+1}^{m^{\prime}}s])$, and hence 
$v([g_{n+1}^ms])=v([g_{n+1}^{m^{\prime}}s])$. Therefore if $a_{m}=a_{m^{\prime}}$, then 
$X_{m, m^{\prime}}=0$. 
If $a_{m}\neq a_{m^{\prime}}$, using Lemma \ref{lem:matrix-coefficients-log}, (4.9.1) and 
$|a_{m}-a_{m^{\prime}}|\leq |m-m^{\prime}|$, we obtain 
\begin{align*}
\| X_{m,m^{\prime}}\|&\leq \frac{\|v([g_{n+1}^{m^{\prime}}s])-v([g_{n+1}^{m}s])\|}{2\pi |m-m^{\prime}|}
\leq \frac{\|x\||\log{a_{m}}-\log{a_{m^{\prime}}}|}{2\pi K|m-m^{\prime}|} \\
&\leq  \frac{\|x\||\log{a_{m}}-\log{a_{m^{\prime}}}|}{2\pi K|a_{m}-a_{m^{\prime}}|}
=\frac{\| x\|}{2\pi K} k(a_{m}, a_{m^{\prime}}).
\end{align*}
Therefore Corollary \ref{cor:operator-valued-estimate} implies that 
$$
\|[\tilde{L}^{(s)}\otimes Q, V^{(s)}]\| \leq \frac{\pi \|x\|}{K}<\varepsilon. 
$$
Since this estimate does not depend on $s$, (4.9.5) and (4.9.6) imply 
$$
\| e^{ix}\vartheta e^{-ix}- u_{\varepsilon}\vartheta u_{\varepsilon}^*\|< \varepsilon.
$$
The proof is complete. 
\end{proof}

\begin{lem}\label{lem:induction}
If $v$ is an element in $\mathcal{U}_0(\mathcal{I}^{\sim})$, 
then there exists a unitary element $u$ in 
$F(\mathcal{W}, \mathcal{W}\otimes\mathcal{E}_n)\cap\mathcal{D}_n^{\prime}$ such that 
$v\vartheta v^*=u\vartheta u^*$. 
\end{lem}
\begin{proof}
Note that $v$ can be written as $v=\gamma e^{ix_1}e^{ix_2}\cdots e^{ix_m}$ for some 
$m\in\mathbb{N}$, $\gamma\in\mathbb{T}$ and self-adjoint elements $x_1, x_2, \ldots, x_m$ in 
$\mathcal{I}$. We show this lemma by induction on $m$. 
The case $m=1$ is
Lemma \ref{lem:key-central-unitary}. Let $m\geq 2$, and assume that there exists
a unitary element $w$ in $F(\mathcal{W}, \mathcal{W}\otimes\mathcal{E}_n)\cap\mathcal{D}_n^{\prime}$
such that
$e^{ix_2}\cdots e^{ix_m}\vartheta e^{-ix_m}\cdots e^{-ix_2}=w\vartheta w^*$.
Since $w$ commutes with $\lambda_{g_{n+1}}$ and $\mathcal{I}$ is an ideal in 
$F(\mathcal{W}, \mathcal{W}\otimes\mathcal{E}_n)\cap\{\lambda_{g_{n+1}}\}^{\prime}$, 
$w^*x_1 w$ is a self-adjoint element in $\mathcal{I}$. 
Hence Lemma \ref{lem:key-central-unitary} implies that there exists a unitary element 
$z$ in $F(\mathcal{W}, \mathcal{W}\otimes\mathcal{E}_n)\cap\mathcal{D}_n^{\prime}$
such that $e^{iw^*x_1w}\vartheta e^{-iw^*x_1w}=z\vartheta z^*$.
Put $u:=wz\in F(\mathcal{W}, \mathcal{W}\otimes\mathcal{E}_n)\cap\mathcal{D}_n^{\prime}$.
Since $we^{iw^*x_1w}=e^{ix_1}w$, we have
\begin{align*}
u\vartheta u^*
&= wz\vartheta z^* w^*=we^{iw^*x_1w}\vartheta e^{-iw^*x_1w}w^*
=e^{ix_1}w\vartheta w^*e^{-ix_1} \\
&= e^{ix_1}e^{ix_2}\cdots e^{ix_m}\vartheta e^{-ix_m}\cdots e^{-ix_2}e^{-ix_1}=v\vartheta v^*.
\end{align*}
The proof is complete.
\end{proof}

\begin{cor}\label{cor:central-unitary}
We have 
$$
\mathrm{Log}{(\lambda_{g_{n+1}})}=\{u\vartheta u^*\; |\; u\in 
\mathcal{U}(F(\mathcal{W}, \mathcal{W}\otimes\mathcal{E}_n)\cap\mathcal{D}_n^{\prime})\}.
$$
\end{cor}
\begin{proof}
It is obvious that the right-hand side is a subset of $\mathrm{Log}(\lambda_{g_{n+1}})$. 
The reverse inclusion follows from Proposition \ref{pro:main-section-3} and Lemma \ref{lem:induction}. 
\end{proof}

\section{Main results}

In this section we show the main results of this paper. 

\begin{thm}\label{thm:Main-1}
For any $n\in\mathbb{N}$, we have 
$$
\mathcal{W}\otimes C_r^*(\mathbb{F}_{n+1}) \cong  
\mathcal{W}\otimes ((C_r^*(\mathbb{F}_n), \tau_{C_r^*(\mathbb{F}_n)})*(C([0,1]), \tau_{\mathrm{Leb}})).
$$ 
\end{thm}
\begin{proof}
Recall that $\mathcal{D}_n=C_r^*(\mathbb{F}_{n+1})$ and
$\mathcal{E}_n=(C_r^*(\mathbb{F}_n), \tau_{C_r^*(\mathbb{F}_n)})*(C([0,1]), \tau_{\mathrm{Leb}})$.
By Lemma \ref{lem:non-empty} and Corollary \ref{cor:central-unitary},  there exists a 
unitary element $[(u_k)_k]$ in 
$F(\mathcal{W}, \mathcal{W}\otimes\mathcal{E}_n)\cap\mathcal{D}_n^{\prime}\cong
F(\mathcal{W}\otimes \mathcal{D}_n, \mathcal{W}\otimes \mathcal{E}_n)$ such that 
$[(u_k)_k]\vartheta [(u_k^*)_k]\in F(\mathcal{W}, \mathcal{W}\otimes\mathcal{D}_n)$. 
By the definition of relative central sequence C$^*$-algebras and $\iota$, 
$(u_k)_k$ is an element in $(\mathcal{W}\otimes \mathcal{E}_n)^{\omega}
\cap(\mathcal{W}\otimes \mathcal{D}_n)^{\prime}$ and there exists an element 
$(z_k)_k$ in $(\mathcal{W}\otimes \mathcal{D}_n)^{\omega}$ such that 
$$
(z_k(a\otimes 1))_k=(u_k(h_k\otimes \vartheta) u_k^*(a\otimes 1))_k
$$
for any $a\in\mathcal{W}$, where $\{h_k\}_{k\in\mathbb{N}}$ is an approximate unit for $\mathcal{W}$. 
In particular, these imply 
$$
(u_k(a\otimes \vartheta)u_{k}^*)_k\in (\mathcal{W}\otimes \mathcal{D}_n)^{\omega}
$$
for any $a\in\mathcal{W}$. 
Since $\mathcal{W}\otimes \mathcal{E}_n$ is generated by $\mathcal{W}\otimes\mathcal{D}_n$ and 
$\{a\otimes\vartheta\; |\; a\in\mathcal{W}\}$, we obtain the conclusion by Proposition 
\ref{pro:rordam-intertwining}. 
\end{proof}

Combining the theorem above with a recent result of Shlyakhtenko \cite{Sh}, we obtain the 
following corollary.  

\begin{cor}\label{cor:main-1}
For any $n, m\geq 2$, $\mathcal{W}\otimes C_{r}^*(\mathbb{F}_{n})$ is isomorphic to 
$\mathcal{W}\otimes C_{r}^*(\mathbb{F}_{m})$. 
\end{cor}
\begin{proof} 
By \cite[Remark 5.7]{Sh} (see also \cite{HP}), 
$(C_r^*(\mathbb{F}_n), \tau_{C_r^*(\mathbb{F}_n)})*(C([0,1]), \tau_{\mathrm{Leb}})$ is isomorphic 
to $C_{r}^*(\mathbb{F}_n)$ for any $n\geq 2$. Therefore 
Theorem \ref{thm:Main-1} implies that 
$\mathcal{W}\otimes C_{r}^*(\mathbb{F}_{n+1})$ is isomorphic to 
$\mathcal{W}\otimes C_{r}^*(\mathbb{F}_{n})$ for any $n\geq 2$. 
By induction, we obtain the conclusion. 
\end{proof}

Combining the corollary above with the result of Kirchberg and Phillips \cite{KP} 
(see also \cite{Kir, Ph}), we obtain the following corollary.  

\begin{cor}\label{cor:main-2}
For any $n, m\geq 2$, $\mathcal{O}_2\otimes C_{r}^*(\mathbb{F}_{n})$ is isomorphic to 
$\mathcal{O}_2\otimes C_{r}^*(\mathbb{F}_{m})$. 
\end{cor}
\begin{proof}
By \cite{KP} and \cite[Proposition 4.1.3]{Ror}, $\mathcal{O}_{2}\otimes \mathcal{W}$ 
is isomorphic to $\mathcal{O}_2\otimes \mathbb{K}$, where $\mathbb{K}$ is the C$^*$-algebra 
of compact operators on $\ell^2(\mathbb{N})$. 
Note that $\mathcal{O}_2$ is isomorphic to $p(\mathcal{O}_{2}\otimes \mathcal{W})p$ 
for any non-zero projection $p$ in $\mathcal{O}_{2}\otimes\mathcal{W}$. 
Furthermore, any two non-zero projections in $\mathcal{O}_2\otimes\mathcal{W}
\otimes C_r^*(\mathbb{F}_m)$ are Murray--von Neumann equivalent because this 
C$^*$-algebra is purely infinite simple and its $K_0$-group is trivial.
Therefore Corollary \ref{cor:main-1} implies that 
\begin{align*}
\mathcal{O}_2\otimes C_{r}^{*}(\mathbb{F}_{n})
&\cong p(\mathcal{O}_{2}\otimes \mathcal{W})p
\otimes  C_{r}^{*}(\mathbb{F}_{n})\cong (p\otimes 1)(\mathcal{O}_2\otimes \mathcal{W}\otimes 
C_{r}^{*}(\mathbb{F}_{n}))(p\otimes 1) \\
&\cong   (p\otimes 1)(\mathcal{O}_2\otimes \mathcal{W}\otimes 
C_{r}^{*}(\mathbb{F}_{m}))(p\otimes 1)\cong p(\mathcal{O}_{2}\otimes \mathcal{W})p
\otimes  C_{r}^{*}(\mathbb{F}_{m}) \\
&\cong \mathcal{O}_2\otimes C_{r}^*(\mathbb{F}_{m}). 
\end{align*}
\end{proof}

\section*{Declaration of the use of AI}
The author used Claude Fable 5.2 and Claude Opus 5.5, AI models developed by Anthropic, 
in the preparation of this paper. 
The main ideas in this paper were suggested by Claude, and 
the author verified them and rewrote the proofs in their present form. 
Claude was also used to check the English and the structure of sentences, 
to find typographical errors, 
and to check details of some proofs. 
The author has independently verified all the mathematical arguments
in this paper and takes full responsibility for the content of this paper.

\end{document}